\documentclass[11pt]{amsart}
\usepackage{amsmath,amssymb,amsthm}
\usepackage[margin=1.15in]{geometry}
\usepackage[hidelinks]{hyperref}

\newtheorem{theorem}{Theorem}[section]
\newtheorem{lemma}[theorem]{Lemma}
\newtheorem{proposition}[theorem]{Proposition}
\newtheorem{corollary}[theorem]{Corollary}

\theoremstyle{definition}

\newtheorem{example}[theorem]{Example}
\newtheorem{question}[theorem]{Question}
\theoremstyle{remark}
\newtheorem{remark}[theorem]{Remark}

\numberwithin{equation}{section}
\newcommand{\Z}{\mathbb{Z}}
\newcommand{\C}{\mathbb{C}}
\newcommand{\amal}[1]{\mathbin{\ast_{#1}}}
\newcommand{\gp}[2]{\langle #1 \mid #2 \rangle}
\DeclareMathOperator{\rk}{rk}

\title{The amalgam conjectures for one-relator groups}
\author{Jinhyuk Son}
\address{Gyeonggibuk Science High School, Uijeongbu, Republic of Korea}


\begin{document}
\begin{abstract}
We prove that every one-relator group with at least three generators admits a Baumslag--Shalen decomposition with a free edge group and vertex groups that are free or one-relator. This answers the existence conjecture in the form stated by Linton and Nyberg-Brodda. We construct a one-ended torsion-free two-generator one-relator group with a Baumslag--Shalen decomposition in which the edge group is free and one vertex group is neither free nor one-relator. This disproves both universal conjectures of Fine and Peluso. For every $k\ge 2$ we construct a one-ended torsion-free two-generator one-relator group admitting a Baumslag--Shalen decomposition with a free edge group and a vertex group that requires exactly $k$ defining relators. We also construct a torsion-free one-relator group with such a decomposition whose vertex group is freely indecomposable and neither free nor one-relator. The decompositions are obtained by converting HNN extensions into amalgamated free products. Twisted second homology gives the lower bound on the number of relators.
\end{abstract}
\maketitle

\section{Introduction}

A decomposition $G\cong A\amal{C}B$ is \emph{proper} if $C\ne A$, $C\ne B$, and $[A:C]\ge 3$ or $[B:C]\ge 3$. A proper decomposition with $A$ and $B$ finitely generated is a \emph{Baumslag--Shalen decomposition}. Baumslag and Shalen \cite{BS90} proved that every finitely presented group of deficiency at least two admits one; in particular so does every one-relator group with at least three generators. Benyash-Krivets \cite{BK98} established the corresponding splitting result for two-generator one-relator groups with torsion; see also \cite[Theorem~2.3.27]{LNB25}. For two-generator torsion-free one-relator groups the existence of a proper decomposition is Wall's question \cite[Question~F2]{Wal79}, \cite[Question~2.3.26]{LNB25}.

Fine and Peluso \cite{FP99} studied the factors of such decompositions and stated the following conjectures for a torsion-free one-relator group $G$.

\begin{enumerate}
\item[(i)] (Strong Amalgam Conjecture) If $G\cong A\amal{C}B$ is a Baumslag--Shalen decomposition, then $C$ is free and each of $A,B$ is free or one-relator.
\item[(ii)] (Amalgam Conjecture) If $G\cong A\amal{C}B$ is a Baumslag--Shalen decomposition with $C$ free, then each of $A,B$ is free or one-relator.
\item[(iii)] (Amalgam Conjecture$^{*}$) $G$ admits a Baumslag--Shalen decomposition $A\amal{C}B$ with $C$ free and each of $A,B$ free or one-relator.
\end{enumerate}

Fine and Peluso proved (ii) up to homology with trivial coefficients \cite[Theorem~2]{FP99}. The conjectures are discussed under the name Baumslag--Shalen conjectures in \cite{BFR19}. A proper decomposition contains a non-abelian free subgroup \cite[\S2.3]{LNB25}, so $\Z^{2}=\gp{a,b}{[a,b]}$ and the Baumslag--Solitar groups $BS(1,n)$ admit none. Linton and Nyberg-Brodda \cite[Conjecture~2.3.28]{LNB25} state the existence conjecture for one-relator groups with at least three generators. Theorem~\ref{thm:A} proves this formulation.

\begin{theorem}\label{thm:A}
Let $G=\gp{X}{r}$ with $X$ finite and $|X|\ge 3$. Then $G$ has a Baumslag--Shalen decomposition
\[
G\cong H\amal{C}F,
\]
where $H$ is a one-relator group or a free group, $C$ and $F$ are free of finite rank, and $[F:C]=\infty$.
\end{theorem}

The associated subgroups in a Magnus--Moldavanskii HNN presentation do not in general generate their free product in the base group. We enlarge one index interval by two on each side without changing the group. The extra generators allow us to conjugate one associated subgroup so that the two generate a proper free product in the base (Lemma~\ref{lem:separate}). Proposition~\ref{prop:conversion} then gives the amalgamated free product decomposition.

\begin{theorem}\label{thm:B}
Let $d=t^{-2}at^{2}$ and
\[
G=\gp{a,t}{(a^{2}d^{-5})^{2}d^{-5}}.
\]
Then $G$ is torsion-free and one-ended, and $G\cong H\amal{D}F$ is a Baumslag--Shalen decomposition with $D\cong F_{4}$, $F\cong F_{3}$ and
\[
H\cong \gp{a,b}{a^{2}=b^{3}}\ast\gp{b',c}{b'^{2}=c^{5}}.
\]
The group $H$ is neither free nor one-relator. Consequently conjectures {\rm(i)} and {\rm(ii)} are false.
\end{theorem}

The group $H$ has trivial second integral homology, in agreement with \cite[Theorem~2]{FP99}. It is distinguished from one-relator groups by a character $\chi\colon H\to\C^{\times}$ with $\dim_{\C}H_{2}(H;\C_{\chi})=2$, and $\chi$ does not extend to $G$. The next theorem shows that the number of relators of the vertex group admits no bound, already among one-ended two-generator groups.

\begin{theorem}\label{thm:C}
For every $k\ge 2$ there is a one-ended torsion-free two-generator one-relator group $G_{k}$ with a Baumslag--Shalen decomposition $G_{k}\cong V\amal{D}R$ such that $D\cong F_{2k}$, $R\cong F_{k+1}$, $V$ has a finite presentation with $k$ relators, and every presentation of $V$ has at least $k$ relators.
\end{theorem}

The vertex groups in Theorems~\ref{thm:B} and~\ref{thm:C} are free products of one-relator groups. The next theorem gives a freely indecomposable vertex group.

\begin{theorem}\label{thm:D}
Let $e=t^{-1}ct$ and
\[
G'=\gp{c,t,w}{\bigl((w^{2}c^{-1})^{2}e^{-5}\bigr)^{2}e^{-5}}.
\]
Then $G'$ is torsion-free, and $G'\cong V\amal{D}F$ is a Baumslag--Shalen decomposition with $D\cong F\cong F_{2}$ and
\[
V\cong\gp{a,b,b',c,w}{a^{2}=b^{3},\ b'^{2}=c^{5},\ w^{2}=ac}.
\]
The group $V$ is freely indecomposable and neither free nor one-relator. In particular $V$ is not a free product of one-relator groups and free groups.
\end{theorem}

In Theorems~\ref{thm:B}--\ref{thm:D} the base group of an HNN extension with one stable letter carries several relators, and the HNN relation together with the relators of the base reduce the presentation of the whole group to one relator. A stabilized form of the conversion is
\begin{equation}\label{eq:double}
(A\amal{C}B)\ast\Z\;\cong\;(A\ast B)\amal{C\ast C}(C\ast\Z)
\end{equation}
(Corollary~\ref{cor:double}); Example~\ref{ex:three} uses it to give a three-generator counterexample to (ii), and the vertex group of Theorem~\ref{thm:D} is obtained from that example by adjoining a square root. The groups of Theorems~\ref{thm:B} and~\ref{thm:C} also have decompositions as in (iii) (Remark~\ref{rem:both}).

\section{Twisted homology and vertex groups}\label{sec:prelim}

For a group $V$ and a homomorphism $\chi\colon V\to\C^{\times}$, $\C_{\chi}$ denotes $\C$ with $V$ acting through $\chi$. We write $F_{n}$ for the free group of rank $n$, $\rk$ for the minimal number of generators, and $\zeta_{m}=e^{2\pi i/m}$. Normal forms in free products and amalgamated free products are used as in \cite{LS77, Ser80}: every non-trivial element of $U\ast W$ is a unique reduced product of non-trivial elements alternately from $U$ and $W$, its \emph{syllables}.

\begin{lemma}\label{lem:bound}
Let $V$ have a presentation with $r$ relators, and let $\chi\colon V\to\C^{\times}$ be a homomorphism. Then $\dim_{\C}H_{2}(V;\C_{\chi})\le r$.
\end{lemma}

\begin{proof}
Let $Y$ be the presentation complex. A $K(V,1)$ is obtained from $Y$ by attaching cells of dimension at least $3$, so $H_{2}(Y;\C_{\chi})\to H_{2}(V;\C_{\chi})$ is surjective \cite{Bro82}. The group $H_{2}(Y;\C_{\chi})$ is the kernel of the boundary map on the twisted cellular chain group $C_{2}(Y;\C_{\chi})\cong\C^{r}$.
\end{proof}

\begin{lemma}\label{lem:torus}
Let $T=\gp{u,v}{u^{p}=v^{q}}$ with $p,q\ge 2$.
\begin{enumerate}
\item $T$ is torsion-free, $u^{p}$ is central, $T/\langle u^{p}\rangle\cong\Z/p\ast\Z/q$, $u\notin\langle v\rangle$ and $v\notin\langle u\rangle$. The group $T$ is freely indecomposable and not cyclic, and if $(p,q)\ne(2,2)$ it contains a non-abelian free subgroup.
\item If $\chi\colon T\to\C^{\times}$ satisfies $\chi(u)^{p}=\chi(v)^{q}=1$ and $\chi(u)\ne 1\ne\chi(v)$, then $\dim_{\C}H_{2}(T;\C_{\chi})=1$.
\end{enumerate}
\end{lemma}

\begin{proof}
(1) The relator $w=u^{p}v^{-q}$ is not a proper power, so $T$ is torsion-free \cite{KMS60}. The element $u^{p}=v^{q}$ commutes with $u$ and $v$, and adding $u^{p}=1$ gives $\Z/p\ast\Z/q$, in which the images of $u$ and $v$ are non-trivial elements of distinct free factors; this gives $u\notin\langle v\rangle$, $v\notin\langle u\rangle$, and a non-abelian free subgroup when $(p,q)\ne(2,2)$. A torsion-free free product of two non-trivial groups has trivial centre, and $T$ is not cyclic, so $T$ is freely indecomposable.

(2) The presentation complex is aspherical \cite{Lyn50}. The twisted chain complex is $0\to\C\to\C^{2}\to\C\to 0$, and the boundary map $\C\to\C^{2}$ is given by the images under $\chi$ of the Fox derivatives \cite{Fox53}
\[
\frac{\partial w}{\partial u}=1+u+\dots+u^{p-1},\qquad
\frac{\partial w}{\partial v}=-u^{p}\bigl(v^{-1}+v^{-2}+\dots+v^{-q}\bigr)
\]
(or of their images under $g\mapsto g^{-1}$, depending on the side convention). In both conventions both entries vanish, since $\chi(u)$ is a $p$-th root of unity different from $1$ and $\chi(v)$ is a $q$-th root of unity different from $1$. Thus $\partial_{2}=0$, and since there are no $3$-cells, $H_{2}(T;\C_{\chi})\cong\C$.
\end{proof}

\begin{corollary}\label{cor:relators}
Let $V=T_{1}\ast\dots\ast T_{k}\ast F$, where $F$ is free of finite rank and $T_{j}=\gp{u_{j},v_{j}}{u_{j}^{p_{j}}=v_{j}^{q_{j}}}$ with $p_{j},q_{j}\ge 2$. Then $V$ has a presentation with $k$ relators and every presentation of $V$ has at least $k$ relators. For $k\ge 2$, $V$ is neither free nor one-relator.
\end{corollary}

\begin{proof}
Define $\chi$ on $V$ by $\chi(u_{j})=\zeta_{p_{j}}$, $\chi(v_{j})=\zeta_{q_{j}}$ and $\chi=1$ on $F$. For $n\ge 2$, homology of a free product with any coefficient module is the direct sum of the homology of the factors, by the Mayer--Vietoris sequence for free products \cite{Bro82}, so Lemma~\ref{lem:torus} gives $\dim_{\C}H_{2}(V;\C_{\chi})=k$. Lemma~\ref{lem:bound} gives the lower bound, and the free product of the given presentations has $k$ relators. Free groups have $H_{2}=0$ with all coefficients.
\end{proof}

The next proposition restricts the vertex groups of decompositions over free groups.

\begin{proposition}\label{prop:restriction}
Let $G$ be a torsion-free one-relator group and $G\cong H\amal{D}R$ with $D$ free. Then for every $\Z G$-module $M$ the group $H_{2}(H;M)$ is isomorphic to a subgroup of $M$. In particular $\dim_{\mathbb{Q}}H_{2}(H;\mathbb{Q})\le 1$, and $\dim_{\C}H_{2}(H;\C_{\chi})\le 1$ for every homomorphism $\chi\colon G\to\C^{\times}$.
\end{proposition}

\begin{proof}
Since $D$ is free, $H_{2}(D;M)=0$, and the Mayer--Vietoris sequence of the amalgamated free product \cite{Bro82} shows that $H_{2}(H;M)\oplus H_{2}(R;M)\to H_{2}(G;M)$ is injective. The presentation complex of $G$ is aspherical \cite{Lyn50} and has one $2$-cell, so $H_{2}(G;M)$ is the kernel of a homomorphism $M\to M^{n}$, where $n$ is the number of generators.
\end{proof}

Proposition~\ref{prop:restriction} excludes vertex groups such as $F_{2}\times\Z$ and $\Z^{2}\ast\Z^{2}$, and its case $M=\mathbb{Q}$ is the bound given by the method of \cite[Theorem~2]{FP99}. In Theorems~\ref{thm:B}--\ref{thm:D} the vertex group $H$ satisfies $\dim_{\C}H_{2}(H;\C_{\chi})\ge 2$ for a character $\chi$ of $H$; by Proposition~\ref{prop:restriction} such $\chi$ does not extend to $G$.

\begin{lemma}\label{lem:oneend}
Let $G$ be a torsion-free group generated by two elements. Suppose $G$ contains a subgroup that is not free and contains a non-abelian free subgroup. Then $G$ is one-ended.
\end{lemma}

\begin{proof}
The group $G$ is infinite and not virtually cyclic, so it does not have $0$ or $2$ ends. If $G$ had infinitely many ends, then by Stallings' theorem \cite{Sta68} $G=G'\ast G''$ with $G',G''\ne 1$. By Grushko's theorem \cite{Gru40} $\rk G'+\rk G''=\rk G\le 2$, so $G'$ and $G''$ are cyclic, hence infinite cyclic, and $G\cong F_{2}$. Subgroups of free groups are free, a contradiction.
\end{proof}

\section{From HNN extensions to amalgamated free products}\label{sec:conversion}

\begin{proposition}\label{prop:conversion}
Let $H$ be a group, $I$ a non-empty finite set, and for $i\in I$ let $\varphi_{i}\colon P_{i}\to Q_{i}$ be an isomorphism between subgroups of $H$. Let
\[
G=\gp{H,\ t_{i}\ (i\in I)}{t_{i}pt_{i}^{-1}=\varphi_{i}(p),\ p\in P_{i},\ i\in I}.
\]
Suppose there are $g_{i},g_{i}'\in H$ such that the subgroups $g_{i}P_{i}g_{i}^{-1}$ and $g_{i}'Q_{i}g_{i}'^{-1}$, $i\in I$, generate their free product $D$ in $H$. Let
\[
R=\mathop{\ast}_{i\in I}\bigl(P_{i}\ast\langle s_{i}\rangle\bigr),
\]
and embed $D$ in $R$ by $g_{i}pg_{i}^{-1}\mapsto p$ and $g_{i}'\varphi_{i}(p)g_{i}'^{-1}\mapsto s_{i}ps_{i}^{-1}$ for $p\in P_{i}$. Then $G\cong H\amal{D}R$ and $[R:D]=\infty$. If $D\ne H$, the decomposition is proper. If every $P_{i}$ is free of finite rank, then $D$ and $R$ are free with
\[
\rk D=2\sum_{i\in I}\rk P_{i},\qquad \rk R=|I|+\sum_{i\in I}\rk P_{i}.
\]
\end{proposition}

\begin{proof}
In $P_{i}\ast\langle s_{i}\rangle$ the subgroups $P_{i}$ and $s_{i}P_{i}s_{i}^{-1}$ generate their free product, by the normal form theorem; for distinct $i$ these subgroups lie in distinct free factors of $R$. Hence the displayed map is an isomorphism of $D$ onto a subgroup of $R$.

Let $\bar P_{i}$ denote the copy of $P_{i}$ in $R$. The group $H\amal{D}R$ is generated by $H$, the $\bar P_{i}$ and the $s_{i}$, subject to the relations of $H$ and of the $\bar P_{i}$, together with $\bar p=g_{i}pg_{i}^{-1}$ and $s_{i}\bar ps_{i}^{-1}=g_{i}'\varphi_{i}(p)g_{i}'^{-1}$. The first family eliminates $\bar P_{i}$, and the relations of $\bar P_{i}$ become consequences of those of $H$. The second family becomes $(g_{i}'^{-1}s_{i}g_{i})\,p\,(g_{i}'^{-1}s_{i}g_{i})^{-1}=\varphi_{i}(p)$, and the substitution $t_{i}=g_{i}'^{-1}s_{i}g_{i}$ yields the presentation of $G$.

The homomorphism $R\to\Z^{I}$ that kills every $P_{i}$ and sends $s_{i}$ to the $i$-th basis vector kills $D$ and is surjective, so $[R:D]=\infty$. The rank formulas follow from $D\cong\ast_{i}(P_{i}\ast P_{i})$ and $R=\ast_{i}(P_{i}\ast\Z)$.
\end{proof}

\begin{lemma}\label{lem:split}
Let $H=H_{1}\ast\dots\ast H_{k}$ with $k\ge 2$, and for each $j$ let $p_{j},q_{j}\in H_{j}$ have infinite order. Put $P=\langle p_{1},\dots,p_{k}\rangle$ and $Q=\langle q_{1},\dots,q_{k}\rangle$. Then $P$ and $Q$ are free on these generators. Let $\alpha\in H_{1}\setminus\langle p_{1}\rangle$, $\beta\in H_{2}\setminus\langle q_{2}\rangle$ and $h=\alpha\beta$. Then $P$ and $hQh^{-1}$ generate their free product $D\cong F_{2k}$, and $D\cap H_{1}=\langle p_{1}\rangle$. In particular $D\ne H$.
\end{lemma}

\begin{proof}
The first claim follows from the normal form theorem. Conjugate by $\alpha^{-1}$; the two subgroups become $\alpha^{-1}P\alpha$ and $\beta Q\beta^{-1}$. A non-trivial element of $P$ has normal form whose $H_{1}$-syllables lie in $\langle p_{1}\rangle$. Since $\alpha\notin\langle p_{1}\rangle$, every non-trivial element of $\alpha^{-1}P\alpha$ has normal form beginning and ending with an $H_{1}$-syllable; for an element of $\langle p_{1}\rangle$ this is the single syllable $\alpha^{-1}p_{1}^{n}\alpha$. In the same way, since $\beta\notin\langle q_{2}\rangle$, every non-trivial element of $\beta Q\beta^{-1}$ has normal form beginning and ending with an $H_{2}$-syllable. Thus an alternating product of non-trivial elements of the two subgroups is in normal form, and it is non-trivial.

An element of $\alpha^{-1}D\alpha$ that involves a non-trivial factor from $\beta Q\beta^{-1}$ has an $H_{2}$-syllable in its normal form. Hence $\alpha^{-1}D\alpha\cap H_{1}=\alpha^{-1}(P\cap H_{1})\alpha=\alpha^{-1}\langle p_{1}\rangle\alpha$, and since $\alpha^{-1}H_{1}\alpha=H_{1}$ we get $D\cap H_{1}=\langle p_{1}\rangle$.
\end{proof}

\begin{corollary}\label{cor:double}
Let $A\amal{C}B$ be an amalgamated free product with $C\ne A$. Then
\[
(A\amal{C}B)\ast\Z\cong(A\ast B)\amal{C\ast C}(C\ast\Z)
\]
is a proper decomposition, where the two copies of $C$ are the images of $C$ in $A$ and in $B$, and in $C\ast\langle s\rangle$ they are $C$ and $sCs^{-1}$.
\end{corollary}

\begin{proof}
Let $\iota_{A}\colon C\to A$ and $\iota_{B}\colon C\to B$ be the inclusions. The HNN extension of $A\ast B$ with stable letter $t$ and $t\iota_{A}(c)t^{-1}=\iota_{B}(c)$ is $(A\amal{C}t^{-1}Bt)\ast\langle t\rangle\cong(A\amal{C}B)\ast\Z$. The subgroups $\iota_{A}(C)$ and $\iota_{B}(C)$ lie in distinct free factors of $A\ast B$, so they generate their free product $D$, and $D\cap A=\iota_{A}(C)\ne A$ by the normal form theorem. Apply Proposition~\ref{prop:conversion} with $g=g'=1$.
\end{proof}

\section{The existence conjecture}\label{sec:existence}

\begin{lemma}\label{lem:separate}
Let $H=K\ast\langle u\rangle$ with $u$ of infinite order, let $P_{0},Q_{0}\le K$, and put $P=P_{0}\ast\langle u\rangle$, $Q=Q_{0}\ast\langle u\rangle$. Let $v\in K\setminus P_{0}$, $z\in K\setminus Q_{0}$ and $h=vuz$. Then $P$ and $hQh^{-1}$ generate their free product $D$ in $H$, and $D\ne H$.
\end{lemma}

\begin{proof}
Conjugate by $v^{-1}$; the two subgroups become $v^{-1}Pv$ and $uzQz^{-1}u^{-1}$. Let $x\in P\setminus\{1\}$. Its normal form in $K\ast\langle u\rangle$ has its $K$-syllables in $P_{0}$. If $x\in P_{0}$, then $v^{-1}xv$ is a single non-trivial $K$-syllable. Otherwise $v^{-1}$ either forms a new $K$-syllable or merges with an initial syllable of $P_{0}$ to a non-trivial one, since $v\notin P_{0}$, and the same holds at the end. Thus every non-trivial element of $v^{-1}Pv$ has normal form beginning and ending with a $K$-syllable. The same argument with $z\notin Q_{0}$ shows that every non-trivial element of $zQz^{-1}$ begins and ends with a $K$-syllable, so every non-trivial element of $uzQz^{-1}u^{-1}$ begins with $u$ and ends with $u^{-1}$. Thus an alternating product of non-trivial elements of the two subgroups is in normal form, and it is non-trivial.

If $h\in D$, then $u\in P$ and $huh^{-1}\in hQh^{-1}$ are conjugate in $D=P\ast hQh^{-1}$. They are non-trivial and lie in distinct free factors, which contradicts the conjugacy theorem for free products \cite[Ch.~IV, \S1]{LS77}. Hence $h\notin D$.
\end{proof}

\begin{proof}[Proof of Theorem~\ref{thm:A}]
If $r$ is freely trivial, $G$ is free of rank $|X|\ge 3$ and $G=\langle x_{1}\rangle\ast\langle X\setminus\{x_{1}\}\rangle$ is a Baumslag--Shalen decomposition with $C=1$. Assume $r\ne 1$. By a Nielsen transformation of $X$ we may write $X=Y\sqcup\{t\}$ with the exponent sum of $t$ in $r$ equal to $0$ \cite{MS73}, \cite[Ch.~IV, \S5]{LS77}, and we replace $r$ by a cyclically reduced conjugate.

If a letter $x\in X$ does not occur in $r$, then $G=\gp{X\setminus\{x\}}{r}\ast\langle x\rangle$. The first factor is non-trivial, since its abelianization has rank at least $|X|-2$, and this is a Baumslag--Shalen decomposition with $C=1$. Assume that every letter of $X$ occurs in $r$.

For $x\in Y$ and $i\in\Z$ put $x_{i}=t^{i}xt^{-i}$. The kernel of $F(X)\to\Z$, $t\mapsto 1$, $Y\mapsto 0$, is free on the $x_{i}$. Let $\rho$ be the rewriting of $r$ in this basis; $\rho$ is cyclically reduced, and every $x\in Y$ contributes a letter $x_{i}$ to $\rho$ \cite[Ch.~IV, \S5]{LS77}. Let $m_{x}$ and $M_{x}$ be the least and greatest $i$ with $x_{i}$ occurring in $\rho$.

Since $|Y|\ge 2$ we can choose distinct $a,b\in Y$. Put
\[
I_{a}=[m_{a}-2,\,M_{a}+2]\cap\Z,\qquad I_{x}=[m_{x},\,M_{x}]\cap\Z\quad(x\in Y\setminus\{a\}),
\]
$p_{x}=\min I_{x}$, $q_{x}=\max I_{x}$, and
\[
H=\gp{x_{i}\ (x\in Y,\ i\in I_{x})}{\rho},\quad
P=\langle x_{i}: p_{x}\le i<q_{x}\rangle,\quad
Q=\langle x_{i}: p_{x}<i\le q_{x}\rangle.
\]
The generating set of $P$ omits $b_{M_{b}}$ and that of $Q$ omits $b_{m_{b}}$; both occur in $\rho$. By the Freiheitssatz \cite{Mag30} $P$ and $Q$ are free on the displayed generators, and $\varphi\colon x_{i}\mapsto x_{i+1}$ is an isomorphism $P\to Q$. Eliminating, for each $x\in Y$, all generators $x_{i}$ but one by the relations $tx_{i}t^{-1}=x_{i+1}$ gives
\begin{equation}\label{eq:magnus}
G\cong\gp{H,t}{tpt^{-1}=\varphi(p),\ p\in P},
\end{equation}
the Magnus--Moldavanskii decomposition \cite{Mol67, MS73}.

Put $u=a_{M_{a}+1}$, $v=a_{M_{a}+2}$, $z=a_{m_{a}-2}$. None of them occurs in $\rho$, so $H=K\ast\langle u\rangle$, where $K$ is generated by the remaining generators with relator $\rho$. The letter $u$ belongs to the free bases of $P$ and of $Q$; removing it gives $P_{0},Q_{0}\le K$ with $P=P_{0}\ast\langle u\rangle$, $Q=Q_{0}\ast\langle u\rangle$. The homomorphism $K\to\Z$ sending $v$ to $1$ and the other generators to $0$ is defined, since $v$ does not occur in $\rho$, and it kills $P_{0}$, since $v=a_{q_{a}}$ is not among the generators of $P_{0}$; hence $v\notin P_{0}$. In the same way $z=a_{p_{a}}\notin Q_{0}$.

By Lemma~\ref{lem:separate} with $h=vuz$, the subgroups $P$ and $hQh^{-1}$ generate their free product $C\ne H$. Proposition~\ref{prop:conversion} applied to \eqref{eq:magnus} with $g=1$, $g'=h$ gives $G\cong H\amal{C}(P\ast\langle s\rangle)$, a Baumslag--Shalen decomposition with $C$ and $F=P\ast\langle s\rangle$ free of finite rank and $[F:C]=\infty$. The group $H$ is a one-relator group.
\end{proof}

\section{A two-generator counterexample}\label{sec:oneended}

Let
\[
A=\gp{a,b}{a^{2}=b^{3}},\qquad B=\gp{b',c}{b'^{2}=c^{5}},\qquad H=A\ast B .
\]
By Lemma~\ref{lem:torus}, $A$ and $B$ are torsion-free, freely indecomposable and contain non-abelian free subgroups, and $a\notin\langle b\rangle$, $c\notin\langle b'\rangle$. Let $P=\langle b,c\rangle$ and $Q=\langle a,b'\rangle$. By Lemma~\ref{lem:split} with $H_{1}=A$, $H_{2}=B$, $(p_{1},q_{1})=(b,a)$ and $(p_{2},q_{2})=(c,b')$, both are free of rank $2$ on these generators. Let $\varphi\colon P\to Q$ be given by $b\mapsto b'$, $c\mapsto a$, and let $G_{1}=\gp{H,t}{tpt^{-1}=\varphi(p),\ p\in P}$.

\begin{lemma}\label{lem:Bpres}
$G_{1}\cong\gp{a,t}{(a^{2}d^{-5})^{2}d^{-5}}$ with $d=t^{-2}at^{2}$.
\end{lemma}

\begin{proof}
$G_{1}=\gp{a,b,b',c,t}{a^{2}=b^{3},\ b'^{2}=c^{5},\ tbt^{-1}=b',\ tct^{-1}=a}$. Eliminating $b'=tbt^{-1}$ and $c=t^{-1}at$ turns $b'^{2}=c^{5}$ into $b^{2}=d^{5}$. The relations $b^{3}=a^{2}$, $b^{2}=d^{5}$ imply $b=b^{3}b^{-2}=a^{2}d^{-5}$; conversely $b=a^{2}d^{-5}$ and $b^{2}=d^{5}$ imply $b^{3}=bb^{2}=a^{2}$. Eliminating $b$ leaves the single relation $(a^{2}d^{-5})^{2}=d^{5}$.
\end{proof}

\begin{proof}[Proof of Theorem~\ref{thm:B}]
By Lemma~\ref{lem:Bpres}, $G=G_{1}$. By Lemma~\ref{lem:split} with $\alpha=a$, $\beta=c$, the subgroups $P$ and $hQh^{-1}$, $h=ac$, generate their free product $D\cong F_{4}$, and $D\ne H$. Proposition~\ref{prop:conversion} with $g=1$, $g'=h$ gives the Baumslag--Shalen decomposition $G\cong H\amal{D}(P\ast\langle s\rangle)$ with $P\ast\langle s\rangle\cong F_{3}$. By Corollary~\ref{cor:relators} with $k=2$ and $\chi(a)=-1$, $\chi(b)=\zeta_{3}$, $\chi(b')=-1$, $\chi(c)=\zeta_{5}$, the group $H$ is neither free nor one-relator. The group $G$ is an HNN extension of the torsion-free group $H$, so it is torsion-free, and it contains $A$. By Lemma~\ref{lem:oneend}, $G$ is one-ended.
\end{proof}

\begin{remark}\label{rem:homology}
In $G$ the relation $tbt^{-1}=b'$ forces $\chi(b)=\chi(b')$ for every character of $G$, so the character $\chi$ above does not extend to $G$. The integral homology $H_{2}(H;\Z)=0$, and the relator of $G$ has exponent sums $(-11,0)$ in $(a,t)$, so $H_{2}(G;\Z)=0$; the decomposition is compatible with \cite[Theorem~2]{FP99}.
\end{remark}

\begin{example}\label{ex:three}
Let $G_{0}=\gp{a,c}{(a^{2}c^{-5})^{2}c^{-5}}$. The computation of Lemma~\ref{lem:Bpres} with $d$ replaced by $c$ gives $G_{0}\cong A\amal{\langle b\rangle=\langle b'\rangle}B$. Corollary~\ref{cor:double}, that is \eqref{eq:double}, yields a proper decomposition
\[
G_{0}\ast\Z\cong(A\ast B)\amal{F_{2}}F_{2}
\]
of the three-generator one-relator group $G_{0}\ast\Z$, with vertex group $A\ast B$ neither free nor one-relator. In general, any one-relator group $A\amal{C}B$ with $C$ free and $A\ast B$ not one-relator gives, by Corollary~\ref{cor:double}, a counterexample to {\rm(ii)}.
\end{example}

\section{Vertex groups with arbitrarily many relators}\label{sec:relators}

Define integers by $(M_{1},N_{1})=(2,3)$ and $(M_{j+1},N_{j+1})=(M_{j}(N_{j}+1),\,2N_{j})$, and let
\[
\Gamma_{k}=\gp{x_{0},\dots,x_{k}}{x_{0}^{2}=x_{1}^{3},\ x_{j}^{N_{j}+1}=x_{j+1}^{2}\ (1\le j<k)} .
\]
Writing the relations of $\Gamma_{k}$ as $x_{i-1}^{p_{i}}=x_{i}^{q_{i}}$, we have $(p_{1},q_{1})=(2,3)$ and $(p_{i},q_{i})=(N_{i-1}+1,2)$ for $i\ge 2$; since $N_{i-1}+1\equiv 1\pmod 3$ and $N_{i-1}+1$ is odd for $i\ge 3$, $\gcd(p_{i},q_{j})=1$ for $i>j$. This is the form of Pietrowski's presentations of one-relator groups with non-trivial centre \cite{Pie74}, and the problem of determining which groups of this form admit one-relator presentations is studied in \cite{MPS73, McC91, Met99}. Lemma~\ref{lem:chain} is an instance of \cite[Lemma~1]{MPS73}; we include the proof.

\begin{lemma}\label{lem:chain}
For $k\ge 1$, $\Gamma_{k}$ is a torsion-free group with a one-relator presentation on the generators $x_{0},x_{k}$, and $x_{0}^{M_{k}}=x_{k}^{N_{k}}$ in $\Gamma_{k}$.
\end{lemma}

\begin{proof}
For $k=1$ this is the defining presentation. Assume the claim for $k$, with $\Gamma_{k}=\gp{x_{0},x_{k}}{r_{k}}$. In $\Gamma_{k+1}$ we have $x_{k}^{N_{k}}=x_{0}^{M_{k}}$, so the relation $x_{k}^{N_{k}+1}=x_{k+1}^{2}$ is equivalent to $x_{k}=x_{k+1}^{2}x_{0}^{-M_{k}}$. Eliminating $x_{k}$ gives $\Gamma_{k+1}=\gp{x_{0},x_{k+1}}{r_{k}(x_{0},x_{k+1}^{2}x_{0}^{-M_{k}})}$. Moreover
\begin{equation}\label{eq:power}
x_{k+1}^{2N_{k}}=(x_{k}^{N_{k}+1})^{N_{k}}=(x_{k}^{N_{k}})^{N_{k}+1}=x_{0}^{M_{k}(N_{k}+1)} .
\end{equation}
The group $\Gamma_{k+1}$ is the amalgamated free product of $\Gamma_{k}$ and $\gp{y,x_{k+1}}{y^{N_{k}+1}=x_{k+1}^{2}}$ along $\langle x_{k}\rangle=\langle y\rangle$, both cyclic of infinite order, so it is torsion-free.
\end{proof}

Let $k\ge 2$, and let
\[
T_{1}=\gp{x_{0},x_{1}}{x_{0}^{2}=x_{1}^{3}},\qquad T_{j+1}=\gp{y_{j},x_{j+1}}{y_{j}^{N_{j}+1}=x_{j+1}^{2}}\quad(1\le j<k),
\]
and $V=T_{1}\ast\dots\ast T_{k}$. Let
\[
P=\langle x_{1},\dots,x_{k}\rangle,\qquad Q=\langle x_{0},y_{1},\dots,y_{k-1}\rangle,
\]
and $\varphi(x_{j})=y_{j}$ for $1\le j<k$, $\varphi(x_{k})=x_{0}$. By Lemma~\ref{lem:split} with $H_{j}=T_{j}$, $(p_{1},q_{1})=(x_{1},x_{0})$ and $(p_{j+1},q_{j+1})=(x_{j+1},y_{j})$, the groups $P$ and $Q$ are free of rank $k$ on these generators, and $\varphi$ is an isomorphism. Let $G_{k}=\gp{V,t}{tpt^{-1}=\varphi(p),\ p\in P}$, and write $\Gamma_{k}=\gp{x_{0},x_{k}}{r_{k}}$ as in Lemma~\ref{lem:chain}.

\begin{lemma}\label{lem:Cpres}
$G_{k}\cong\gp{x,t}{r_{k}(t^{k}xt^{-k},x)}$.
\end{lemma}

\begin{proof}
Eliminate $y_{j}=tx_{j}t^{-1}$ and $x_{0}=tx_{k}t^{-1}$, and put $X_{j}=t^{-j}x_{j}t^{j}$ for $1\le j\le k$. Conjugating by $t^{-(j+1)}$, the relation $(tx_{j}t^{-1})^{N_{j}+1}=x_{j+1}^{2}$ becomes $X_{j}^{N_{j}+1}=X_{j+1}^{2}$. Conjugating by $t^{-1}$, the relation $(tx_{k}t^{-1})^{2}=x_{1}^{3}$ becomes $X_{0}^{2}=X_{1}^{3}$ with $X_{0}=t^{k}X_{k}t^{-k}$. Hence
\[
G_{k}\cong\gp{X_{0},\dots,X_{k},t}{X_{0}^{2}=X_{1}^{3},\ X_{j}^{N_{j}+1}=X_{j+1}^{2}\ (1\le j<k),\ X_{0}=t^{k}X_{k}t^{-k}}.
\]
By Lemma~\ref{lem:chain} the relations on $X_{0},\dots,X_{k}$ reduce to $r_{k}(X_{0},X_{k})$ on the generators $X_{0},X_{k}$, and eliminating $X_{0}$ gives the claim with $x=X_{k}$.
\end{proof}

\begin{proof}[Proof of Theorem~\ref{thm:C}]
By Lemma~\ref{lem:Cpres}, $G_{k}$ is a two-generator one-relator group. By Lemma~\ref{lem:torus}, $x_{0}\notin\langle x_{1}\rangle$ in $T_{1}$ and $x_{2}\notin\langle y_{1}\rangle$ in $T_{2}$. Lemma~\ref{lem:split} with $\alpha=x_{0}$, $\beta=x_{2}$ and Proposition~\ref{prop:conversion} with $g=1$, $g'=x_{0}x_{2}$ give the Baumslag--Shalen decomposition $G_{k}\cong V\amal{D}(P\ast\langle s\rangle)$ with $D\cong F_{2k}$ and $P\ast\langle s\rangle\cong F_{k+1}$. By Corollary~\ref{cor:relators}, $V$ has a presentation with $k$ relators and none with fewer. The group $G_{k}$ is an HNN extension of the torsion-free group $V$, so it is torsion-free, and it contains $T_{1}$. By Lemmas~\ref{lem:torus} and~\ref{lem:oneend}, $G_{k}$ is one-ended.
\end{proof}

\begin{remark}
For $k=2$ the vertex group of Theorem~\ref{thm:C} is $\gp{x_{0},x_{1}}{x_{0}^{2}=x_{1}^{3}}\ast\gp{y_{1},x_{2}}{y_{1}^{4}=x_{2}^{2}}$. Theorem~\ref{thm:B} uses the factor $\gp{b',c}{b'^{2}=c^{5}}$ in place of the second factor.
\end{remark}

\begin{remark}\label{rem:both}
The groups of Theorems~\ref{thm:B} and~\ref{thm:C} satisfy conjecture {\rm(iii)}. With $s=t^{k}$,
\[
G_{k}\cong K_{k}\amal{\langle s\rangle=\langle t^{k}\rangle}\langle t\rangle,\qquad K_{k}=\gp{x,s}{r_{k}(sxs^{-1},x)},
\]
and similarly $G\cong\gp{a,s}{(a^{2}d^{-5})^{2}d^{-5}}\amal{\langle s\rangle=\langle t^{2}\rangle}\langle t\rangle$ with $d=s^{-1}as$ for the group of Theorem~\ref{thm:B}. The element $s$ has infinite order in $K_{k}$, since the exponent sum of $s$ in the relator is $0$; it has index $k\ge 2$ in $\langle t\rangle$ and infinite index in $K_{k}$, since $K_{k}$ contains $X_{0}=sxs^{-1}$ and $X_{1}$, which generate a conjugate of $T_{1}$ (notation of Lemma~\ref{lem:Cpres}); in the case of Theorem~\ref{thm:B} the vertex group contains $a$ and $b=a^{2}d^{-5}$, which generate $A$. Hence these are Baumslag--Shalen decompositions with edge group $\Z$ and vertex groups one-relator and free. Each of these groups therefore satisfies {\rm(iii)} and has a second decomposition over a free group, from Theorem~\ref{thm:B} or~\ref{thm:C}, that violates {\rm(ii)}.
\end{remark}

\section{Freely indecomposable vertex groups}\label{sec:indec}

Let $A$, $B$ be as in Section~\ref{sec:oneended}, and let
\[
V=(A\ast B)\amal{\langle ac\rangle=\langle w^{2}\rangle}\langle w\rangle=\gp{a,b,b',c,w}{a^{2}=b^{3},\ b'^{2}=c^{5},\ w^{2}=ac}.
\]
The element $ac$ has infinite order in $A\ast B$, so $V$ is an amalgamated free product over an infinite cyclic group and contains $A\ast B$. Let $G'_{1}=\gp{V,t}{tbt^{-1}=b'}$.

\begin{lemma}\label{lem:Dpres}
$G'_{1}\cong\gp{c,t,w}{\bigl((w^{2}c^{-1})^{2}e^{-5}\bigr)^{2}e^{-5}}$ with $e=t^{-1}ct$.
\end{lemma}

\begin{proof}
Eliminating $b'=tbt^{-1}$ turns $b'^{2}=c^{5}$ into $b^{2}=e^{5}$. As in the proof of Lemma~\ref{lem:Bpres}, the relations $a^{2}=b^{3}$ and $b^{2}=e^{5}$ are equivalent to $b=a^{2}e^{-5}$ together with $(a^{2}e^{-5})^{2}=e^{5}$. Eliminating $b$, and then $a=w^{2}c^{-1}$, leaves the displayed relator.
\end{proof}

\begin{lemma}\label{lem:indec}
The group $V$ is freely indecomposable.
\end{lemma}

\begin{proof}
Suppose $V=X\ast Y$ with $X,Y\ne 1$, and let $\mathcal{T}$ be the Bass--Serre tree of this decomposition \cite{Ser80}. Edge stabilizers are trivial, so a non-trivial elliptic element fixes exactly one vertex, and $V$ fixes no vertex. The groups $A$ and $B$ are finitely generated and freely indecomposable by Lemma~\ref{lem:torus}, and they are not of the form $K\ast\Z$; hence each fixes a vertex of $\mathcal{T}$, say $p$ and $q$.

If $p=q$, then $w^{2}=ac$ is a non-trivial element fixing $p$. Powers of hyperbolic elements are hyperbolic, so $w$ is elliptic, and its fixed vertex is fixed by $w^{2}$, so it is $p$. Then $V=\langle A,B,w\rangle$ fixes $p$, a contradiction.

Let $p\ne q$ and $\ell=d(p,q)$. Since $a$ fixes only $p$ and $c$ fixes only $q$, the element $ac$ is hyperbolic of translation length $2\ell$, and its axis passes through $q$, $p$ and $aq$ in this order \cite[Ch.~I, \S6]{Ser80}. The element $w$ is hyperbolic with $w^{2}=ac$, so it has the same axis and translation length $\ell$, and $wq=p$. Hence $\tilde c=wcw^{-1}$ fixes $p$. From $w^{2}=ac=aw^{-1}\tilde cw$ we get $w\tilde c^{-1}w=a$. Put $u=w\tilde c^{-1}$; then $u^{2}=w\tilde c^{-1}w\tilde c^{-1}=a\tilde c^{-1}$, which fixes $p$. In $H_{1}(V;\mathbb{Q})=\mathbb{Q}^{5}/\langle 2a-3b,\ 2b'-5c,\ 2w-a-c\rangle$ the class of $a-c$ is non-zero, since a combination of the three relations equal to $a-c$ has vanishing coefficients at $b$, $b'$ and $w$. Hence $a\ne\tilde c$, so $u^{2}\ne 1$. Then $u$ is elliptic, and its fixed vertex is fixed by $u^{2}$, so it is $p$. Then $w=u\tilde c$ fixes $p$, which contradicts that $w$ is hyperbolic.
\end{proof}

\begin{proof}[Proof of Theorem~\ref{thm:D}]
By Lemma~\ref{lem:Dpres}, $G'=G'_{1}$. The subgroups $\langle b\rangle$ and $\langle b'\rangle$ lie in distinct free factors of $A\ast B\le V$, so they generate their free product $D\cong F_{2}$, and $D\cap A=\langle b\rangle\ne A$. Proposition~\ref{prop:conversion} with $g=g'=1$ gives the Baumslag--Shalen decomposition $G'\cong V\amal{D}(\langle b\rangle\ast\langle s\rangle)$. The group $V$ is an amalgamated free product of torsion-free groups, so $V$ and $G'$ are torsion-free.

Let $\chi(a)=-1$, $\chi(b)=\zeta_{3}$, $\chi(b')=-1$, $\chi(c)=\zeta_{5}$, and let $\chi(w)$ be a square root of $\chi(a)\chi(c)$. This defines $\chi\colon V\to\C^{\times}$. Since $H_{2}(\Z;\C_{\chi})=0$, the Mayer--Vietoris sequence of $V=(A\ast B)\amal{\Z}\langle w\rangle$ \cite{Bro82} shows that $H_{2}(A\ast B;\C_{\chi})\to H_{2}(V;\C_{\chi})$ is injective, and Corollary~\ref{cor:relators} gives $\dim_{\C}H_{2}(V;\C_{\chi})\ge 2$. By Lemma~\ref{lem:bound}, $V$ is not one-relator, and $V$ is not free. By Lemma~\ref{lem:indec}, $V$ is freely indecomposable, so it is not a free product of one-relator groups and free groups.
\end{proof}

\section{A remaining question}\label{sec:questions}

For two-generator torsion-free one-relator groups, conjecture {\rm(iii)} splits into Wall's question \cite[Question~F2]{Wal79} and the following question.

\begin{question}
Does conjecture {\rm(iii)} hold for every torsion-free two-generator one-relator group that admits a proper decomposition?
\end{question}

\section*{Disclosure}
ChatGPT (OpenAI) and Claude (Anthropic) were used in the preparation of this paper. Uses included English drafting, checking literature and citations, and looking for errors or gaps in arguments and in steps proposed by the author. The constructions and proofs are the author's. The author checked the mathematics, citations and attribution, and takes responsibility for the content.

\end{document}